\documentclass[11pt,a4paper]{article}
\usepackage[T1]{fontenc}
\usepackage{lmodern}
\usepackage[british]{babel}
\usepackage[margin=27mm]{geometry}
\usepackage{microtype}
\usepackage[hidelinks]{hyperref}
\title{The Alienation of Mathematics}
\author{Volkan Yildiz}
\date{December 2026}
\begin{document}
\maketitle

\begin{abstract}
What happens to the mathematician when mathematics no longer depends on the mathematician's labour? Artificial intelligence makes this question increasingly relevant. A proof produced by a machine may be mathematically sound, but the person receiving it has not necessarily undergone the intellectual process of discovery. Drawing on Marx's account of alienated labour and Feynman's remarks on the pleasure of discovery, this article considers the possibility that mathematics could flourish while its human producers become increasingly detached from the activity itself. It examines why mathematicians might accept this change and whether their labour could eventually become redundant.
\end{abstract}

{\small\textbf{Keywords:} artificial intelligence; mathematics; alienation; intellectual labour; mathematical discovery.\par
\textbf{MSC 2020:} 00A30, 01A80.\par}
\vspace{0.5em}

The introduction of machinery into agriculture didn't put an end to agriculture. It did, however, mean that the same amount of food could be produced by far fewer people working the land. Could something similar happen in maths? As AI gets better at doing mathematics, might we find ourselves in a situation where more mathematics is being produced but less human labour is required to produce it?

For a mathematician there is rather more to solving a problem than getting the answer. Much of what one learns about mathematics comes from trying to prove things for oneself. So the question I'm interested in here is not so much how much mathematics AI might be capable of producing, but what happens to the activity of doing mathematics when much of the reasoning can be done for us.

\section*{Alienation from mathematical activity}

In the Economic and Philosophic Manuscripts of 1844 Marx writes: `The production of too many useful things produces too many useless people' \cite{marxneeds}. The word `useless' here has to be understood in relation to the prevailing system of production. A person may cease to be of any economic use to that system without having diminished in any way in their worth as a human being. Marx also discusses the alienation of the worker both from the product of his labour and from the activity of production itself \cite{marxlabour}.

Think of a mathematician working on a difficult problem. You can quite easily spend weeks or even months trying to get an argument to work only to find that there's a fundamental problem with it. But it would be wrong to say that nothing had come of those months of work. You might now understand something about the problem that you didn't understand before. You might have stumbled across a connection with another area of mathematics, or simply come to understand why a seemingly promising approach doesn't work.

Now suppose that AI gives you a correct and complete proof of the theorem. You read through the proof and understand every step of it. Even so, there's quite a difference between understanding a proof that someone (or something) has given you and arriving at that proof yourself. As far as the truth of the theorem is concerned it makes no difference whether a human being or a machine has proved it. But as far as the mathematician is concerned there's a considerable difference.

It becomes more of a problem when the decision about whether or not to use AI is no longer entirely a personal one. Suppose you want to spend six months working on a problem. Other people working in your field are getting through similar problems in a matter of days with the help of AI. Given the importance attached to publications in an academic career, how easy is it going to be to justify spending those six months working on the problem yourself?

It's not difficult to imagine someone having quite a successful career as a mathematician, publishing plenty of papers and gaining recognition for their work, whilst doing relatively little of the mathematics that appears in those papers.

Some mathematicians might be quite happy with this arrangement. They may feel that what they've gained through the use of AI more than compensates for what they've given up. But the fact that someone has adapted to a particular way of working doesn't necessarily mean that they haven't become alienated from their work. Nor does the fact that mathematicians can work quite successfully alongside AI at present mean that there will always be a need for them to do so.

\section*{The pleasure of discovery}

In his 1981 interview `The Pleasure of Finding Things Out', Richard Feynman said: `The prize is the pleasure of finding the thing out, the kick in the discovery' \cite{feynman}.

Anyone who enjoys doing maths will probably know what he means by this. You've been stuck on a problem for a couple of days, perhaps getting quite annoyed with yourself over it, and then something occurs to you which makes the whole thing fall into place. It's partly because you've had such difficulty with the problem that you get so much pleasure out of eventually solving it. Being shown the solution, however ingenious it might be, isn't quite the same.

Of course there has never been any requirement that a mathematician should do everything from scratch. We make use of other people's results all the time, and there is little to be gained from spending hours doing some tedious calculation that a computer could do in a fraction of a second. It may well be that AI takes care of a lot of the less interesting aspects of a particular piece of mathematics and leaves the mathematician free to do the more interesting bits. It might also allow them to tackle problems that they would never previously have thought of attempting.

But what if the part of the work that we're handing over to AI is the very part that we enjoy doing? And what if, for the professional reasons mentioned above, we find ourselves in a position where it's increasingly difficult not to hand it over? There is something rather odd about being relieved of the burden of doing something that you actually wanted to do in the first place.

\section*{Mathematics without mathematicians}

Suppose we go a bit further and imagine an AI which can not only prove theorems but can also decide what is worth investigating, formulate new conjectures and check its own work. It's conceivable that at some point there might be very little need for human mathematicians at all. There would still be mathematics being done, perhaps on a scale that we can scarcely imagine at present, but its development would no longer depend on human intellectual labour.

This wouldn't necessarily put an end to mathematics as a human pursuit. There's no reason why people shouldn't carry on doing maths simply because they enjoy it, provided that they have the time and the opportunity to do so. Indeed, some mathematicians might get a good deal more pleasure out of mathematics if they didn't have to worry about getting a paper published at the end of every piece of work they undertook.

It's worth distinguishing here between losing one's job as a mathematician and becoming alienated from the activity of doing mathematics. Someone who no longer earns a living from mathematics might still have a very rich mathematical life. On the other hand, someone who earns a perfectly good living as a mathematician might find that they do less and less of the work that drew them to mathematics in the first place.

Whether we will ever get to the point where human mathematicians are no longer needed is another matter. But we don't need to get anywhere near that point for some of these questions to arise. What concerns me is the possibility that the production of mathematical knowledge might become increasingly detached from the process by which human beings develop their own mathematical understanding. We could end up with far more mathematics than we've ever had before without necessarily being any the better for it as people who think mathematically.

\vspace{ 2cm }

\noindent\small\textit{Note on preparation:} 
I used OpenAI’s ChatGPT to assist with drafting, proofreading the text. I take full responsibility for the final content and the arguments presented.

\end{document}